\documentclass[11pt,a4paper]{article}
\usepackage[T1]{fontenc}
\usepackage[utf8]{inputenc}
\usepackage{lmodern}
\usepackage{amsmath,amssymb,amsthm}
\usepackage[a4paper,margin=30mm]{geometry}
\usepackage{microtype}
\usepackage[hidelinks]{hyperref}

\newlength{\statementskip}
\newtheoremstyle{spacedplain}
  {\statementskip}{\statementskip}{\itshape}{}%
  {\bfseries}{.}{.5em}{}
\newtheoremstyle{spaceddefinition}
  {\statementskip}{\statementskip}{\normalfont}{}%
  {\bfseries}{.}{.5em}{}
\theoremstyle{spacedplain}
\newtheorem{theorem}{Theorem}
\newtheorem{lemma}[theorem]{Lemma}
\newtheorem{corollary}[theorem]{Corollary}
\newtheorem*{quotedtheorem}{Theorem}
\newtheorem*{preliminarycorollary}{Corollary}
\theoremstyle{spaceddefinition}
\newtheorem{definition}{Definition}
\newtheorem{question}{Question}

\newcommand{\PA}{\mathrm{PA}}
\newcommand{\CTm}{\mathrm{CT}^{-}}
\newcommand{\CTz}{\mathrm{CT}_{0}}
\newcommand{\PS}{\mathrm{PS}}
\newcommand{\REG}{\mathrm{REG}}
\newcommand{\DC}{\mathrm{DC}}
\newcommand{\DCout}{\mathrm{DC\text{-}out}}
\newcommand{\DCin}{\mathrm{DC\text{-}in}}
\newcommand{\QFC}{\mathrm{QFC}}
\newcommand{\PropRef}{\mathrm{PropRef}}
\newcommand{\LPA}{L_{\mathrm{PA}}}
\newcommand{\LT}{L_T}
\newcommand{\Sent}{\mathrm{Sent}_{\LPA}}
\newcommand{\ClTerm}{\mathrm{ClTerm}_{\LPA}}
\newcommand{\SentSeq}{\mathrm{SentSeq}_{\LPA}}
\newcommand{\Taut}{\mathrm{Taut}}
\newcommand{\num}[1]{\underline{#1}}
\newcommand{\seq}{\bar\varphi}
\newcommand{\concat}{\mathbin{{}^{\frown}}}
\newcommand{\Th}{\mathrm{Th}}

\title{Nonconservativity of $\CTm+\PS$ over $\PA$}
\author{Cezary Cie\'sli\'nski \\ Faculty of Philosophy, University of Warsaw}
\date{}
\begin{document}
\maketitle

\section{Introduction}
One of the central problems in the study of axiomatic truth theories is to understand the relationship between the properties of the truth predicate and the arithmetical strength of the theories axiomatizing it. A particularly striking illustration of this problem is provided by the compositional theory of truth over Peano Arithmetic ($\PA$). By a classical result due to Kotlarski, Krajewski and Lachlan \cite{KKL}, the theory $\CTm$, which axiomatizes the compositional properties of truth for arithmetical sentences without extending the induction scheme to the language containing the truth predicate, is conservative over $\PA$. On the other hand, extending $\CTm$ by even bounded induction in the language with the truth predicate yields a nonconservative theory, commonly denoted by $\CTz$ (see \cite{WLbounded}).

A natural question is which additional truth-theoretic principles can be imposed on the compositional truth predicate without compromising conservativity. This question has given rise to a line of research concerned with what Ali Enayat has called the Tarski boundary, the dividing line between conservative and nonconservative extensions of the basic compositional theory (see \cite{Lightness,WLstrong,TwoHalves}). One of the remarkable phenomena discovered in the course of this research is that a number of prima facie quite different truth-theoretic principles turn out to be equivalent, over $\CTm$, to bounded induction for the truth predicate. Thus, principles which make no explicit reference to induction may nevertheless recover its full strength.

An important motivation for this line of research came from the study of pathologies of satisfaction classes. A compositional truth predicate may exhibit highly counterintuitive behaviour on nonstandard sentences. For instance, a disjunction consisting of a nonstandard number of occurrences of the sentence $0\neq 0$ may be true according to such a predicate. This naturally raises the question of which additional conditions on satisfaction classes would eliminate these pathologies and what the arithmetical cost of imposing such conditions would be.

To the best of my knowledge, the first author to explicitly investigate this problem in terms of closure under nonstandard propositional reasoning was Fredrik Engstr\"om. In his licentiate thesis \cite[Section 5.2]{Engstrom}, he considered satisfaction classes closed under propositional proofs in the sense of the underlying model of arithmetic and asked whether every countable recursively saturated model of $\PA$ admits such a satisfaction class.

A negative answer to Engstr\"om's question follows from a result proved in \cite{Pathologies}: the principle of propositional reflection, stating that every arithmetical sentence propositionally derivable from true premises is itself true, is equivalent over $\CTm$ (with the numeral-based quantifier axioms) to bounded induction in the language with the truth predicate. In particular, closure under propositional reasoning is sufficient to derive the global reflection principle for $\PA$, which states that every theorem of $\PA$ is true.

This result, however, left open a closely related and arguably more fundamental question. Rather than requiring the set of true sentences to be closed under propositional reasoning, one may merely require it to contain all propositional tautologies. More precisely, consider the following principle of propositional soundness:
\begin{quote}
\textbf{(PS)} Every arithmetical sentence which is a propositional tautology is true.
\end{quote}
Here the quantification extends to all sentences recognized as propositional tautologies by the underlying model of arithmetic, including those of nonstandard complexity. The question of whether $\PS$ can be conservatively added to $\CTm$ was raised in \cite[p.~336]{Pathologies}. It remained open for over fifteen years, despite substantial progress in our understanding of the Tarski boundary; see, in particular, \cite[Section 5, Question 2]{WLstrong}, \cite[p.~225]{Lightness}, \cite[footnote 41]{Interpreting}, \cite[Question 2]{TwoHalves}, and \cite{WQFC,WSaturation}. The question was still listed as unresolved in the 2025 revision of the survey \cite{SEPTruth}.

There were reasons to expect that the answer might be positive. Unlike propositional reflection, $\PS$ does not require the truth predicate to respect arbitrary propositional inferences from true premises. In this respect, it appears to be a local rather than a global truth-theoretic principle: whether a given sentence is required to be true by $\PS$ depends only on its syntactic properties, and not on the behaviour of the truth predicate on any other sentences. The distinction between local and global principles has served as a heuristic in the investigation of the Tarski boundary (see \cite{WSaturation}).

Subsequent developments, however, revealed that propositional soundness has more strength than one might initially expect. Wcis\l o \cite{WQFC} showed that $\PS$, when combined with the principle of quantifier-free correctness ($\QFC$), yields a theory equivalent to $\CTz$. The latter principle requires that every sentence deemed true by the arithmetically definable truth predicate for quantifier-free sentences be true according to the compositional truth predicate. Since $\QFC$ itself can be conservatively added to $\CTm$, this result indicated a substantial obstacle to establishing the conservativity of $\CTm+\PS$ by methods that would also secure quantifier-free correctness.

An alternative proof of the same result was given in \cite[Proposition 15]{TwoHalves}, making use of the notion of an outer disjunction. This notion emerged from investigations into the strength of disjunctive correctness, the principle that a disjunction of arbitrary finite length (in the sense of the underlying model) is true if and only if it has a true disjunct. Enayat and Pakhomov \cite{EP} showed that the addition of disjunctive correctness to $\CTm$ yields a theory equivalent to $\CTz$. Roughly speaking, outer disjunctions provide a way of encoding sequences of sentences by single sentences whose truth values satisfy certain natural conditions for disjunctions, even though the sentences in question need not themselves be syntactically disjunctions. The general result concerning outer disjunctions established in \cite[Proposition 13]{TwoHalves} will play a crucial role in the present paper.

More recently, Wcis\l o \cite{WSaturation} established a number of saturation-like properties of models of $\CTm+\PS$, including strengthened versions of nonstandard overspill. These results demonstrated that propositional soundness, despite its apparently local character, has significant global consequences for the behaviour of the truth predicate and provided further motivation for investigating its relation to bounded induction.

In the present paper, I settle the problem by showing that propositional soundness alone is sufficient to recover bounded induction for the compositional truth predicate. More precisely, the main result is that $\CTm+\PS$ is deductively equivalent to $\CTz$ and is therefore not conservative over $\PA$.

In fact, the result holds without assuming the regularity axiom ($\REG$), which requires that the substitution of co-denoting closed terms does not affect the truth value of the resulting sentences. I do, however, adopt the numeral-based formulation of the compositional axioms for quantifiers. The precise axiomatization of the theory and the definition of outer disjunctions are given in Section~\ref{sec:prelim}.

The main idea of the proof is to show that propositional soundness suffices to construct outer disjunctions without appealing to quantifier-free correctness. To this end, I introduce a family of arithmetical formulas which act as selectors: their truth values under suitable numeral substitutions can be determined using propositional soundness together with the truth of two arithmetical literals. The crucial observation is that numeral substitution may create syntactically identical atomic sentences at different positions in a long Boolean formula. By arranging these identities into suitable chains of biconditionals, we can control the truth values of arbitrarily many selector formulas using only two arithmetical literals. The construction thus exploits the interaction between propositional soundness and compositionality for quantifiers, even though $\PS$ itself makes no reference to quantificational reasoning.

\section{Preliminaries}\label{sec:prelim}
\subsection{Notational conventions}
Throughout the paper, $\PA$ (Peano Arithmetic) will be our base theory, formulated in the language $\LPA=\{0,S,+,\times\}$ (with equality). We assume familiarity with the standard techniques of arithmetization of syntax. As usual, we will not distinguish notationally between syntactic objects and their G\"odel codes. We will also use arithmetically definable syntactic operations as if they were function symbols in our language.

By $\Sent$ we denote the arithmetically definable set of sentences of the language of arithmetic, and by $\ClTerm$ the set of closed arithmetical terms. Similarly, $\SentSeq$ denotes the set of coded sequences of arithmetical sentences. Expressions such as $\forall\varphi\in\Sent$ are abbreviations for suitably relativized quantifiers.

For a number $n$, we write $\num n$ for the numeral $S^n0$, i.e., the term obtained by applying the successor symbol $n$ times to $0$. For a closed arithmetical term $t$, we write $t^\circ$ for its value. Thus, in particular, $\PA$ proves that $(\num n)^\circ=n$. If $\psi(x)$ is a formula with at most one free variable, then $\psi(t)$ denotes the result of substituting a closed term $t$ for all free occurrences of $x$ in $\psi$. In particular, $\psi(\num n)$ denotes the result of substituting the numeral for $n$.

We will usually write a coded sequence of sentences as $\seq=(\varphi_1,\ldots,\varphi_c)$. By $\seq\concat\langle\psi\rangle$ we denote the sequence obtained by appending the sentence $\psi$ to $\seq$. For a nonempty coded sequence of sentences, we write
\[
 \bigvee_{i=1}^{c}\varphi_i\qquad\text{and}\qquad
 \bigwedge_{i=1}^{c}\varphi_i
\]
for its disjunction and conjunction, respectively. Parentheses in these expressions are grouped to the left. Thus,
\[
 \bigvee_{i=1}^{c+1}\varphi_i=
 \left(\bigvee_{i=1}^{c}\varphi_i\right)\vee\varphi_{c+1}.
\]
All the above syntactic notions are understood internally to a model of arithmetic. In particular, the sequences under consideration may be of nonstandard length, and the sentences occurring in them may be of nonstandard complexity.

\subsection{Compositional truth}
Let $\LT=\LPA\cup\{T\}$, where $T$ is a fresh unary predicate symbol, intended to apply to (the codes of) true arithmetical sentences. We will often write $T\varphi$ instead of $T(\varphi)$.

\begin{definition}\label{def:CT}
By $\CTm$ we mean the theory extending $\PA$ in the language $\LT$ with the following axioms:
\begin{itemize}
\item Domain:
\[
 \forall x\,(Tx\to x\in\Sent).
\]
\item Atomic truth:
\[
 \forall s,t\in\ClTerm\,\bigl(T(s=t)\equiv s^\circ=t^\circ\bigr).
\]
\item Compositionality for Boolean connectives:
\begin{gather*}
 \forall\varphi\in\Sent\,\bigl(T\neg\varphi\equiv\neg T\varphi\bigr),\\
 \forall\varphi,\psi\in\Sent\,\bigl(T(\varphi\vee\psi)\equiv T\varphi\vee T\psi\bigr),\\
 \forall\varphi,\psi\in\Sent\,\bigl(T(\varphi\wedge\psi)\equiv T\varphi\wedge T\psi\bigr).
\end{gather*}
\item Compositionality for quantifiers:
\begin{gather*}
 T(\exists x\,\psi(x))\equiv\exists n\,T\psi(\num n),\\
 T(\forall x\,\psi(x))\equiv\forall n\,T\psi(\num n),
\end{gather*}
where the last two axioms are universally quantified over codes of variables $x$ and arithmetical formulas $\psi(x)$ with no free variables other than, possibly, $x$.
\end{itemize}
The induction scheme of $\PA$ is not extended to formulas containing the truth predicate. By $\CTz$ we mean the extension of $\CTm$ by the induction scheme for $\Delta_0$ formulas of $\LT$ (with the usual convention for bounded arithmetical quantifiers).
\end{definition}

We take implication and biconditional in arithmetical sentences to be the usual Boolean abbreviations. The order relation in such sentences is the usual arithmetical abbreviation in $\LPA$. In discussing bounded induction we use the conventional notation for bounded quantification, or equivalently the definitional extension by the order relation on the arithmetical base.

Two features of our formulation of $\CTm$ deserve to be emphasized. First, we adopt the numeral-based rather than the term-based version of the compositional axioms for quantifiers. In the latter version, the compositional axiom for the existential quantifier takes the following form:
\[
 T(\exists x\,\psi(x))\equiv\exists t\in\ClTerm\,T\psi(t),
\]
and analogously for the universal quantifier.

Second, we do not include the regularity axiom ($\REG$). This axiom states that substituting closed terms with the same values into an arithmetical formula does not affect the truth value of the resulting sentence. More precisely, for any formula $\varphi$ and any two appropriate sequences of closed terms $\bar s$ and $\bar t$, it requires that
\[
 \bar s^\circ=\bar t^\circ\to
 \bigl(T\varphi(\bar s)\equiv T\varphi(\bar t)\bigr),
\]
where equality on the left-hand side is understood componentwise and the axiom is universally quantified over codes of the relevant formulas and term sequences.

In the presence of $\REG$, the numeral-based and the term-based versions of the compositional axioms for quantifiers are equivalent. Without $\REG$, however, the choice between these two formulations may be significant. For a discussion of this issue in the context of the Tarski boundary, see the section on the role of the regularity axiom in \cite{TwoHalves}. Throughout the paper, unless explicitly stated otherwise, $\CTm$ and $\CTz$ are understood in the numeral-based version, without $\REG$.

\subsection{Propositional soundness}
Let $\Taut(\theta)$ be the standard arithmetical predicate expressing that $\theta$ is an arithmetical sentence which is a propositional tautology. More explicitly, given an arithmetical sentence $\theta$, we consider its propositional structure, treating atomic sentences and sentences whose principal logical symbol is a quantifier as propositional atoms, without analyzing their internal structure any further. Identical sentences occurring as propositional atoms are assigned the same propositional variable. The predicate $\Taut(\theta)$ expresses that every coded Boolean valuation of these propositional atoms assigns the value $1$ to $\theta$.

In particular, no arithmetical or quantificational reasoning is involved in determining whether a sentence is a propositional tautology. For example, the sentence $0=0$, although true in every model of $\PA$, is not a propositional tautology, whereas the sentence $(0=0)\vee\neg(0=0)$ is one.

\begin{definition}\label{def:PS}
By \emph{propositional soundness} ($\PS$) we mean the following single axiom:
\[
 \forall\theta\in\Sent\,\bigl(\Taut(\theta)\to T\theta\bigr).
\]
\end{definition}

It is worth stressing that $\PS$ is not a scheme ranging over standard propositional tautologies. Each standard propositional tautology gives rise to a substitution scheme already provable in $\CTm$, by finitely many applications of compositionality. The strength of $\PS$ resides in its uniform character.

The axiom $\PS$ is provable in $\CTz$. Indeed, given a coded propositional tautology, bounded induction allows us to code the $T$-values of its propositional atoms as a Boolean valuation. Bounded induction on the stages of the corresponding Boolean evaluation, using the compositional axioms for connectives, then shows that the evaluation agrees with $T$ on the whole sentence. In these applications of induction, the arithmetical sequences and bounds for coding the Boolean values can be fixed in advance; only the Boolean values themselves depend on $T$. Since the sentence is a tautology, its value is $1$. Thus, $\CTm+\PS\subseteq\CTz$. This argument uses neither $\REG$ nor compositionality for quantifiers. Our main objective is to establish the reverse inclusion.

\subsection{Disjunctive correctness and outer disjunctions}
We will make use of a general result concerning the strength of disjunctive correctness, established in \cite{TwoHalves}.

\begin{definition}\label{def:DC}
By \emph{disjunctive correctness} ($\DC$) we mean the following principle, universally quantified over nonempty coded sequences of arithmetical sentences $\seq=(\varphi_1,\ldots,\varphi_c)$:
\[
 T\left(\bigvee_{i=1}^{c}\varphi_i\right)
 \equiv\exists i\,(1\leq i\leq c\wedge T\varphi_i).
\]
The two directions of this equivalence will be referred to as $\DCout$ and $\DCin$, respectively. Thus, $\DCout$ states that every true disjunction has a true disjunct:
\[
 T\left(\bigvee_{i=1}^{c}\varphi_i\right)
 \to\exists i\,(1\leq i\leq c\wedge T\varphi_i),
\]
whereas $\DCin$ states that every disjunction with a true disjunct is true:
\[
 \exists i\,(1\leq i\leq c\wedge T\varphi_i)
 \to T\left(\bigvee_{i=1}^{c}\varphi_i\right).
\]
\end{definition}

By a result of Enayat and Pakhomov \cite{EP}, the theory $\CTm+\DC$ is equivalent to $\CTz$. Subsequently, it was shown in \cite{TwoHalves} that, with the above convention concerning the grouping of parentheses, $\DCout$ alone suffices to obtain the same result, whereas $\DCin$ can be conservatively added to $\CTm$. For the applicability of these results to the numeral-based theory without $\REG$, see the discussion of regularity in \cite{TwoHalves}.

For our purposes, the crucial observation is that in order to recover bounded induction for the truth predicate, one need not establish disjunctive correctness for syntactically defined disjunctions. It suffices to find a uniform way of assigning sentences to coded sequences of sentences such that certain semantic properties of disjunctions are preserved. This is captured by the following notion, introduced in \cite[Definition 12]{TwoHalves}. The formulation below is restricted to the case of arithmetically definable, $\PA$-provably total functions, which suffices for our purposes.

\begin{definition}\label{def:outer}
Let $U$ be a theory extending $\CTm$. We say that $U$ has \emph{outer disjunctions} if there exists an arithmetically definable function $D$, provably total in $\PA$, which assigns an arithmetical sentence to every coded sequence of arithmetical sentences, such that the following two conditions hold provably in $U$, uniformly for all coded sequences $\seq=(\varphi_1,\ldots,\varphi_c)$ and all arithmetical sentences $\psi$:
\begin{enumerate}
\item[(i)] $TD(\seq\concat\langle\psi\rangle)\equiv TD(\seq)\vee T\psi$;
\item[(ii)] $TD(\seq)\to\exists i\,(1\leq i\leq c\wedge T\varphi_i)$.
\end{enumerate}
We call $D(\seq)$ an outer disjunction of $\varphi_1,\ldots,\varphi_c$.
\end{definition}

Notice that there are no restrictions on the syntactic form of $D(\seq)$. In particular, the sentence $D(\seq)$ need not itself be a disjunction, and it may contain quantifiers even if all the members of $\seq$ are quantifier-free. The following result will be the main tool in our proof.

\begin{quotedtheorem}[\cite{TwoHalves}, Proposition 13]\label{thm:outer}
Let $U$ be a theory extending $\CTm$. If $U$ has outer disjunctions, then $U$ contains $\CTz$.
\end{quotedtheorem}

Importantly, the theorem remains valid without the regularity axiom, provided that the numeral-based version of the compositional axioms for quantifiers is adopted (see the discussion of regularity in \cite{TwoHalves}). An immediate consequence is the following observation (cf. \cite[Theorem 29]{TwoHalves}).

\begin{preliminarycorollary}\label{cor:outer}
Let $U$ be a theory extending $\CTm$. Suppose that there exists an arithmetically definable function $D$, provably total in $\PA$, which assigns an arithmetical sentence to every nonempty coded sequence of arithmetical sentences and such that $U$ proves, uniformly for all such sequences $\seq=(\varphi_1,\ldots,\varphi_c)$,
\[
 TD(\seq)\equiv\exists i\,(1\leq i\leq c\wedge T\varphi_i).
\]
Then $U$ contains $\CTz$.
\end{preliminarycorollary}
\begin{proof}
Extend $D$ to the empty sequence by putting $D(\langle\rangle):=(0\neq 0)$. Both defining conditions for outer disjunctions follow immediately from the displayed equivalence and atomic truth. The claim follows from the preceding theorem.
\end{proof}

\section{The main result}\label{sec:main}
Our objective is to prove the following theorem.

\begin{theorem}\label{thm:main}
The theory $\CTm+\PS$ is deductively equivalent to $\CTz$. In particular, it proves disjunctive correctness (and hence $\DCout$) and is not conservative over $\PA$.
\end{theorem}

Recall that both theories are formulated without the regularity axiom and with the numeral-based compositional axioms for quantifiers. In view of the corollary in Section~\ref{sec:prelim}, it suffices to construct an outer disjunction with the stronger property stated there. To this end, we use selector formulas whose correctness follows from $\PS$ and the truth of two arithmetical literals.

\subsection{The selector lemma}\label{sec:selector}
\begin{lemma}\label{lem:selector}
There is a primitive recursive construction which, given $c\geq 1$, produces a sentence $H$ and a coded sequence of formulas $\psi_1(x),\ldots,\psi_c(x)$ with one free variable. $\PA$ proves that $H$ is a conjunction of two arithmetically true literals and that, for all $i,j\in[1,c]$,
\begin{itemize}
\item if $i=j$, then $\Taut(\psi_j(\num i))$;
\item if $i\neq j$, then $\Taut(H\to\neg\psi_j(\num i))$.
\end{itemize}
Moreover, $\CTm$ proves $TH$ uniformly in $c$.
\end{lemma}
\begin{proof}
Fix $c\geq 1$ and put $n=c!$. Define
\[
 H:=(\num n=\num n)\wedge\neg(\num{2n}=\num n).
\]
By atomic truth and compositionality for negation and conjunction, $\CTm$ proves $TH$.

For each $j\in[1,c]$, define the formula
\begin{equation}\label{eq:selector}
 \psi_j(x):=\bigwedge_{k=0}^{2n}
 \bigl((S^kx=\num n)\equiv(\num{k+j}=\num n)\bigr).
\end{equation}
Substituting the numeral $\num i$ for $x$, we obtain
\begin{equation}\label{eq:substitution}
 \psi_j(\num i)=\bigwedge_{k=0}^{2n}
 \bigl(\num{k+i}=\num n\equiv\num{k+j}=\num n\bigr).
\end{equation}
The passage from \eqref{eq:selector} to \eqref{eq:substitution} relies on the syntactic identity $S^k\num i=\num{k+i}$, rather than merely on the equality of the values of these terms. In the remainder of this proof, we omit the underlining of numerals within arithmetical equations for readability. Thus, for example, $n+rd=n$ denotes the equation between the numerals for $n+rd$ and $n$, not an equation containing addition or multiplication symbols.

If $i=j$, every conjunct of \eqref{eq:substitution} is of the form $k+i=n\equiv k+i=n$. Thus $\PA$ proves that $\psi_i(\num i)$ is a tautology.

Suppose that $i\neq j$. We show that $H\to\neg\psi_j(\num i)$ is a propositional tautology.

\medskip\noindent\textbf{Case 1: $i<j$.}
Let $d=j-i$. Since $1\leq d\leq c$ and $n=c!$, there exists $m$ such that $n=md$. For every $r<m$, put
\[
 k_r=(n-i)+rd.
\]
All these indices belong to the interval $[0,2n]$. Indeed, $k_0=n-i\geq 0$, since $i\leq c\leq n$, and
\[
 k_{m-1}=n-i+(m-1)d=2n-j\leq 2n.
\]
Moreover, for every $r<m$,
\[
 \begin{aligned}
 k_r+i&=(n-i)+rd+i\\
       &=n+rd,
 \end{aligned}
\]
and
\[
 \begin{aligned}
 k_r+j&=(n-i)+rd+j\\
       &=n+rd+(j-i)\\
       &=n+(r+1)d.
 \end{aligned}
\]
Consequently, for every $r<m$, the conjunct of $\psi_j(\num i)$ corresponding to $k_r$ is
\[
 n+rd=n\equiv n+(r+1)d=n.
\]
Thus $\psi_j(\num i)$ contains the following chain of biconditionals:
\[
 \begin{aligned}
 n=n&\equiv n+d=n,\\
 &\ \vdots\\
 n+(m-1)d=n&\equiv n+md=n.
 \end{aligned}
\]
Since $md=n$, the right-hand side of the last biconditional is $2n=n$.

\medskip\noindent\textbf{Case 2: $i>j$.}
Let $d=i-j$. Again, since $1\leq d\leq c$ and $n=c!$, there exists $m$ such that $n=md$. This time, for every $r<m$, put
\[
 k_r=(n-j)+rd.
\]
As before, all these indices belong to the interval $[0,2n]$, since $k_0=n-j\geq 0$ and
\[
 k_{m-1}=n-j+(m-1)d=2n-i\leq 2n.
\]
For every $r<m$, we have
\[
 \begin{aligned}
 k_r+i&=(n-j)+rd+i\\
       &=n+rd+(i-j)\\
       &=n+(r+1)d,
 \end{aligned}
\]
and
\[
 \begin{aligned}
 k_r+j&=(n-j)+rd+j\\
       &=n+rd.
 \end{aligned}
\]
Consequently, for every $r<m$, the conjunct of $\psi_j(\num i)$ corresponding to $k_r$ is
\[
 n+(r+1)d=n\equiv n+rd=n.
\]
Thus $\psi_j(\num i)$ contains the following chain of biconditionals:
\[
 \begin{aligned}
 n+d=n&\equiv n=n,\\
 &\ \vdots\\
 n+md=n&\equiv n+(m-1)d=n.
 \end{aligned}
\]
Again, since $md=n$, the left-hand side of the last biconditional is $2n=n$.

In either case, any coded Boolean valuation satisfying $\psi_j(\num i)$ must assign the same value to the atoms
\[
 n=n,\quad n+d=n,\quad n+2d=n,\quad\ldots,\quad 2n=n.
\]
More precisely, if $v$ is such a valuation, then for every $r<m$ we have
\[
 v(\num{n+rd}=\num n)=v(\num{n+(r+1)d}=\num n).
\]
By arithmetical induction on $r$, $\PA$ proves that $v$ assigns the same value to $n=n$ and $n+rd=n$, for every $r\leq m$. Since $n+md=2n$, the implication
\[
 \psi_j(\num i)\to(n=n\equiv 2n=n)
\]
is a propositional tautology. On the other hand,
\[
 H\to\neg(n=n\equiv 2n=n)
\]
is also a propositional tautology. Hence so is
\[
 H\to\neg\psi_j(\num i).
\]
All the syntactic operations involved in the construction are primitive recursive: they consist of forming numerals, iterating the successor symbol, and forming biconditionals and coded conjunctions. The entire argument concerning propositional tautologies is formalizable in $\PA$, using only arithmetical induction on coded Boolean evaluations. In particular, the tautologicity claims are proved uniformly in $c,i,j$.
\end{proof}

\subsection{Construction of an outer disjunction}\label{sec:construction}
We now work in $\CTm+\PS$. Let $\seq=(\varphi_1,\ldots,\varphi_c)$ be an arbitrary nonempty coded sequence of arithmetical sentences. Using the selectors from Lemma~\ref{lem:selector}, define
\begin{equation}\label{eq:F}
 F_{\seq}(x):=\bigvee_{j=1}^{c}(\psi_j(x)\wedge\varphi_j).
\end{equation}
Fix an arbitrary $i\in[1,c]$. We claim that
\begin{equation}\label{eq:taut}
 H\to\bigl(F_{\seq}(\num i)\equiv\varphi_i\bigr)
\end{equation}
is a propositional tautology. Indeed, in any coded Boolean valuation satisfying $H$, the selector $\psi_i(\num i)$ has value $1$, whereas every other selector $\psi_j(\num i)$ has value $0$, by Lemma~\ref{lem:selector}. The value of the disjunction in \eqref{eq:F} after substitution of $\num i$ is therefore exactly the value of $\varphi_i$. This argument is purely arithmetical and is formalizable in $\PA$ uniformly in the sequence and the index $i$.

By $\PS$, $T$ applies to the sentence \eqref{eq:taut}. Since $TH$, a fixed finite number of applications of compositionality for the Boolean connectives yields
\begin{equation}\label{eq:Fcorrect}
 TF_{\seq}(\num i)\equiv T\varphi_i.
\end{equation}
In particular, we do not apply compositionality successively to all the members of the long disjunction. Rather, we apply $\PS$ directly to the single tautological implication \eqref{eq:taut}.

Now define the arithmetical sentence
\begin{equation}\label{eq:D}
 D(\seq):=\exists x\,(1\leq x\leq\num c\wedge F_{\seq}(x)).
\end{equation}
By compositionality for the existential quantifier and conjunction, and uniform disquotation for the fixed arithmetical formula defining the order condition, we have
\[
 TD(\seq)\equiv\exists i\,(1\leq i\leq c\wedge TF_{\seq}(\num i)).
\]
Here the relevant instance of uniform disquotation is
\[
 T(1\leq\num i\leq\num c)\equiv 1\leq i\leq c,
\]
which follows from $\CTm$ alone by finitely many applications of the compositional axioms to the fixed formula defining the order condition. In particular, this step requires neither regularity nor quantifier-free correctness. By \eqref{eq:Fcorrect}, we obtain, uniformly for all nonempty coded sequences of sentences,
\begin{equation}\label{eq:Dcorrect}
 TD(\seq)\equiv\exists i\,(1\leq i\leq c\wedge T\varphi_i).
\end{equation}
The function $D$ is primitive recursive and provably total in $\PA$: it is obtained from the construction in Lemma~\ref{lem:selector} by forming the coded disjunction \eqref{eq:F} and adding the bounded existential quantification in \eqref{eq:D}. Put $D(\langle\rangle):=(0\neq0)$, so that \eqref{eq:Dcorrect} also holds for the empty sequence.

\subsection{Proof of the main theorem}
\begin{proof}[Proof of Theorem~\ref{thm:main}]
The two defining conditions for an outer disjunction (Definition~\ref{def:outer}) follow from \eqref{eq:Dcorrect}. For every coded sequence $\seq$ and every arithmetical sentence $\psi$, we have
\begin{gather*}
 TD(\seq\concat\langle\psi\rangle)\equiv TD(\seq)\vee T\psi,\\
 TD(\seq)\to\exists i\,(1\leq i\leq c\wedge T\varphi_i).
\end{gather*}
By \cite[Proposition 13]{TwoHalves}, in its numeral-based version without $\REG$, the existence of outer disjunctions implies $\Delta_0$ induction in the language containing the truth predicate. Hence $\CTm+\PS$ contains $\CTz$. Conversely, as noted in Section~\ref{sec:prelim}, $\PS$ is provable in $\CTz$. Thus $\CTm+\PS$ is deductively equivalent to $\CTz$. Disjunctive correctness and nonconservativity over $\PA$ follow from the corresponding results for $\CTz$.
\end{proof}

\section{Consequences and open questions}\label{sec:conclusion}
\subsection{Some consequences of the main theorem}
The main theorem provides a characterization of the models of $\PA$ which admit a compositional truth predicate satisfying propositional soundness, in the countable recursively saturated case.

\begin{corollary}\label{cor:model}
Let $M$ be a countable recursively saturated model of $\PA$. The following conditions are equivalent:
\begin{enumerate}
\item $M$ admits an expansion to a model of $\CTm+\PS$.
\item $M$ admits an expansion to a model of $\CTz$.
\item $M$ satisfies every arithmetical consequence of $\CTz$.
\end{enumerate}
\end{corollary}
\begin{proof}
The equivalence of (1) and (2) follows from Theorem~\ref{thm:main}, and (2) implies (3) immediately. Suppose that (3) holds. Then $\Th(M)\cup\CTz$ is consistent: otherwise, by compactness, some arithmetical sentence true in $M$ would have its negation provable in $\CTz$. Since $M$ is countable and recursively saturated, it is resplendent. The theory $\CTz$ is recursively axiomatizable in the finite expansion of the language by $T$. Hence $M$ admits an expansion to a model of $\CTz$, establishing (2).
\end{proof}

In particular, not every countable recursively saturated model of $\PA$ admits a compositional truth predicate satisfying propositional soundness. Thus the negative answer to Engstr\"om's question concerning closure under propositional reasoning persists even if closure is replaced by the weaker requirement that all propositional tautologies be true. Here the statement is formulated for truth predicates; the usual connection with satisfaction classes can be made in the presence of appropriate extensionality conditions.

A further consequence concerns quantifier-free correctness. Let $\mathrm{Tr}_{\mathrm{qf}}$ be the arithmetically definable truth predicate for quantifier-free sentences. Since $\CTz$ proves agreement between $T$ and $\mathrm{Tr}_{\mathrm{qf}}$ on such sentences, we obtain the following corollary.

\begin{corollary}\label{cor:qfc}
The theory $\CTm+\PS$ proves quantifier-free correctness ($\QFC$). In fact, for every quantifier-free arithmetical sentence $\theta$, it proves uniformly that
\[
 T\theta\equiv\mathrm{Tr}_{\mathrm{qf}}(\theta).
\]
\end{corollary}
\begin{proof}
In $\CTz$, bounded induction on a coded Boolean evaluation shows agreement with $T$, using atomic truth at the leaves. Apply Theorem~\ref{thm:main}.
\end{proof}

Thus the additional principle used in \cite{WQFC} and \cite[Proposition 15]{TwoHalves} to establish nonconservativity is in fact redundant in the presence of $\PS$.

The result also bears on the distinction between local and global truth-theoretic principles discussed in the introduction. Although $\PS$ merely stipulates that an arithmetically definable class of sentences belongs to the extension of $T$, the theory $\CTm+\PS$ proves the principle of propositional reflection ($\PropRef$), by Theorem~\ref{thm:main} and the known equivalence of $\PropRef$ with $\CTz$. In other words, the local requirement of containing all propositional tautologies, in the presence of compositionality, already suffices to ensure closure under arbitrary coded propositional proofs from true premises.

The mechanism behind this result depends on the interaction of atomic truth, propositional soundness, and compositionality for quantifiers. Propositional soundness allows us to control the truth values of arbitrarily long Boolean formulas after numeral substitution using only two arithmetical literals. The quantifier axioms then allow us to turn that control into a uniform truth-theoretic principle for coded sequences of sentences. None of the three ingredients explicitly imposes induction on the truth predicate, yet together they suffice to recover bounded induction.

\subsection{Open questions}
The proof exploits particular features of the language of arithmetic and of the formulation of the compositional axioms. This suggests two questions.

\begin{question}\label{q:terms}
Is $\CTm+\PS$ conservative over $\PA$ if $\REG$ is omitted and the term-based compositional axioms for quantifiers are adopted?
\end{question}

The present argument does not resolve this question. For an arbitrary closed term $t$, the expression $S^kt$ need not be syntactically identical to the numeral $\num{k+t^\circ}$. The term-based quantifier axiom therefore does not guarantee that a witness to the truth of \eqref{eq:D} is a numeral, and the argument establishing \eqref{eq:Dcorrect} breaks down. There is also a separate difficulty: as pointed out in the discussion of regularity in \cite{TwoHalves}, it is not known whether bounded induction for the truth predicate in the term-based version without $\REG$ yields a nonconservative extension of $\PA$. In the presence of $\REG$, of course, the two formulations of the quantifier axioms are equivalent, and our main result applies to either of them.

\begin{question}\label{q:relational}
Can propositional soundness be conservatively added to the compositional satisfaction theory over Peano Arithmetic formulated in a purely relational language?
\end{question}

The intended setting here is a compositional satisfaction theory for a relational presentation of arithmetic, with satisfaction evaluated relative to assignments. Propositional soundness is understood as requiring satisfaction, under every appropriate assignment, of all formulas recognized as propositional tautologies. Such a formulation avoids relying on the availability of closed terms as names for arbitrary elements of the underlying model.

The selector construction in Lemma~\ref{lem:selector} makes essential use of the term $S^kx$ and the syntactic identity produced by numeral substitution. In a purely relational language, iterates of the successor function have to be represented by formulas rather than terms. In particular, the natural translations of the relevant equations involve quantification, and there is no immediate reason why they should preserve the Boolean structure used in the proof. Thus the usual definitional equivalence between the functional and relational presentations of arithmetic does not, by itself, settle Question~\ref{q:relational}.

More generally, one may ask to what extent the position of a truth-theoretic principle relative to the Tarski boundary is invariant under definitional equivalence of the base theories, when corresponding compositional truth or satisfaction theories and corresponding soundness principles are adopted. The present result provides a concrete reason to investigate this issue, without settling whether such invariance holds.

\end{document}